\documentclass[12pt]{amsart}
\usepackage{amsmath,amssymb,amsbsy,amsfonts,amsthm,latexsym,mathabx,
            amsopn,amstext,amsxtra,euscript,amscd,stmaryrd,mathrsfs,
            cite,array,mathtools,enumerate,mathrsfs
}

\usepackage{url}
\usepackage[colorlinks,linkcolor=blue,anchorcolor=blue,citecolor=blue,backref=page]{hyperref}

\usepackage{color}
\usepackage{float}

\hypersetup{breaklinks=true}

\usepackage[english]{babel}

\usepackage{mathtools}
\usepackage{todonotes}

\usepackage{enumitem}

\usepackage{mathtools}
\usepackage{todonotes}
\usepackage{url}
\usepackage[colorlinks,linkcolor=blue,anchorcolor=blue,citecolor=blue,backref=page]{hyperref}

 \newcommand{\h}{\mathsf{h}}
  \newcommand{\su}{\mathsf{w}}
   \newcommand{\sL}{\mathsf{L}}

\begin{document}

\newtheorem{theorem}{Theorem}
\newtheorem{lemma}[theorem]{Lemma}
\newtheorem{claim}[theorem]{Claim}
\newtheorem{cor}[theorem]{Corollary}
\newtheorem{prop}[theorem]{Proposition}
\newtheorem{definition}[theorem]{Definition}
\newtheorem{question}[theorem]{Open Question}
\newtheorem{example}[theorem]{Example}
\newtheorem{remark}[theorem]{Remark}
\newtheorem{conj}[theorem]{Conjecture}

\numberwithin{equation}{section}
\numberwithin{theorem}{section}

 \newcommand{\F}{\mathbb{F}}
\newcommand{\K}{\mathbb{K}}
\newcommand{\D}[1]{D\(#1\)}
\def\scr{\scriptstyle}
\def\\{\cr}
\def\({\left(}
\def\){\right)}
\def\[{\left[}
\def\]{\right]}
\def\<{\langle}
\def\>{\rangle}
\def\fl#1{\left\lfloor#1\right\rfloor}
\def\rf#1{\left\lceil#1\right\rceil}
\def\le{\leqslant}
\def\ge{\geqslant}
\def\eps{\varepsilon}
\def\mand{\qquad\mbox{and}\qquad}

\def\vec#1{\mathbf{#1}}

\newcommand{\lcm}{\operatorname{lcm}}

\def\bl#1{\begin{color}{blue}#1\end{color}} 

\newcommand{\C}{\mathbb{C}}
\newcommand{\Fq}{\mathbb{F}_q}
\newcommand{\Fp}{\mathbb{F}_p}
\newcommand{\Disc}[1]{\mathrm{Disc}\(#1\)}
\newcommand{\Res}[1]{\mathrm{Res}\(#1\)}
\newcommand{\ord}{\mathrm{ord}}

\newcommand{\Q}{\mathbb{Q}}
\newcommand{\Z}{\mathbb{Z}}
\renewcommand{\L}{\mathbb{L}}

\newcommand{\Norm}{\mathrm{Norm}}

\def\cA{{\mathcal A}}
\def\cB{{\mathcal B}}
\def\cC{{\mathcal C}}
\def\cD{{\mathcal D}}
\def\cE{{\mathcal E}}
\def\cF{{\mathcal F}}
\def\cG{{\mathcal G}}
\def\cH{{\mathcal H}}
\def\cI{{\mathcal I}}
\def\cJ{{\mathcal J}}
\def\cK{{\mathcal K}}
\def\cL{{\mathcal L}}
\def\cM{{\mathcal M}}
\def\cN{{\mathcal N}}
\def\cO{{\mathcal O}}
\def\cP{{\mathcal P}}
\def\cQ{{\mathcal Q}}
\def\cR{{\mathcal R}}
\def\cS{{\mathcal S}}
\def\cT{{\mathcal T}}
\def\cU{{\mathcal U}}
\def\cV{{\mathcal V}}
\def\cW{{\mathcal W}}
\def\cX{{\mathcal X}}
\def\cY{{\mathcal Y}}
\def\cZ{{\mathcal Z}}

\def\fra{{\mathfrak a}} 
\def\frb{{\mathfrak b}}
\def\frc{{\mathfrak c}}
\def\frd{{\mathfrak d}}
\def\fre{{\mathfrak e}}
\def\frf{{\mathfrak f}}
\def\frg{{\mathfrak g}}
\def\frh{{\mathfrak h}}
\def\fri{{\mathfrak i}}
\def\frj{{\mathfrak j}}
\def\frk{{\mathfrak k}}
\def\frl{{\mathfrak l}}
\def\frm{{\mathfrak m}}
\def\frn{{\mathfrak n}}
\def\fro{{\mathfrak o}}
\def\frp{{\mathfrak p}}
\def\frq{{\mathfrak q}}
\def\frr{{\mathfrak r}}
\def\frs{{\mathfrak s}}
\def\frt{{\mathfrak t}}
\def\fru{{\mathfrak u}}
\def\frv{{\mathfrak v}}
\def\frw{{\mathfrak w}}
\def\frx{{\mathfrak x}}
\def\fry{{\mathfrak y}}
\def\frz{{\mathfrak z}}

\def\ovQ{\overline{\Q}}
\def \brho{\boldsymbol{\rho}}

\def \fP {\mathfrak P}

\def \Prob{{\mathrm {}}}
\def\e{\mathbf{e}}
\def\ep{{\mathbf{\,e}}_p}
\def\epp{{\mathbf{\,e}}_{p^2}}
\def\em{{\mathbf{\,e}}_m}

\newcommand{\sP}{\ensuremath{\mathscr{P}}}
\newcommand{\sR}{\ensuremath{\mathscr{R}}}
\newcommand{\sDI}{\ensuremath{\mathscr{DI}}}
\newcommand{\DI}{\ensuremath{\mathrm{DI}}}

\newcommand{\set}[1]{\left\{#1\right\}}

\newcommand{\Orb}[1]{\mathrm{Orb}\(#1\)}
\newcommand{\aOrb}[1]{\overline{\mathrm{Orb}}\(#1\)}
\def \PrePer{{\mathrm{PrePer}}}
\def \Per{{\mathrm{Per}}}

\def \Nm{{\mathrm{Nm}}}
\def \Gal{{\mathrm{Gal}}}
\newcommand{\rad}{\textrm{rad}}

\newenvironment{notation}[0]{%
  \begin{list}%
    {}%
    {\setlength{\itemindent}{0pt}
     \setlength{\labelwidth}{1\parindent}
     \setlength{\labelsep}{\parindent}
     \setlength{\leftmargin}{2\parindent}
     \setlength{\itemsep}{0pt}
     }%
   }%
  {\end{list}}

\definecolor{dgreen}{rgb}{0.,0.6,0.}
\def\tgreen#1{\begin{color}{dgreen}{\it{#1}}\end{color}}
\def\tblue#1{\begin{color}{blue}{\it{#1}}\end{color}}
\def\tred#1{\begin{color}{red}#1\end{color}}
\def\tmagenta#1{\begin{color}{magenta}{\it{#1}}\end{color}}
\def\tNavyBlue#1{\begin{color}{NavyBlue}{\it{#1}}\end{color}}
\def\tMaroon#1{\begin{color}{Maroon}{\it{#1}}\end{color}}

\title[Dynamical irreducibility modulo primes]{On the sparsity of primes preserving dynamical irreducibility of polynomials}

\author[A. Ostafe] {Alina Ostafe}
\address{School of Mathematics and Statistics, University of New South Wales, Sydney NSW 2052, Australia}
\email{alina.ostafe@unsw.edu.au}

 \author[I.~E.~Shparlinski]{Igor E. Shparlinski}
 \address{School of Mathematics and Statistics, University of New South Wales.
 Sydney, NSW 2052, Australia}
 \email{igor.shparlinski@unsw.edu.au}
 
 \author[D. T. Tran]{Dat T. Tran}
  \address{School of Mathematics and Statistics, University of New South Wales.
 Sydney, NSW 2052, Australia}
 \email{dat.t.tran@unsw.edu.au}
 
 \begin{abstract} 
 Motivated by a well-known open question in arithmetic dynamics,
 L.~M{\'e}rai, A.~Ostafe and I.~E.~Shparlinski (2021), 
have shown, for a class of polynomials $f \in \Z[X]$, 
 that, under some natural 
 conditions (necessary for quadratic polynomials),  the set of primes $p$, 
 such that all iterations of $f$ are irreducible 
 modulo $p$, is of relative density zero, with an explicit estimate on the rate 
 of decay. 
 Here we introduce several new ideas and obtain a substantial quantitative improvement. 
 In particular, we obtain a bound with a power saving for a broader special class of polynomials, 
 which includes all generic quadratic polynomials.  \end{abstract}

\pagenumbering{arabic}


\maketitle

\tableofcontents

\section{Introduction}
\subsection{Motivation}
\label{sec:mot} 

Given a polynomial $f\in \K[X]$ over a field $\K$,
we say that it is  {\it dynamically irreducible\/} if all iterates 
$$
  f^{(0)}(X)  = X, \qquad f^{(n)}(X)  = f\(f^{(n-1)}(X)\), \quad
  n =1, 2, \ldots\,.
$$
are irreducible. We note that this property is also known as {\it stability\/} and 
has been used in a number of works,  see, for example,~\cite{Ali,AyMcQ,Gomez_Nicolas,GNOS,Jon1,JB,Kon1,Kon2}. 
However, as in~\cite{MOS}, we prefer to use the more informative term of dynamical irreducibility, 
introduced by Heath-Brown and Micheli~\cite{H-BM}.

For a polynomial $f\in\Q[X]$ and a prime $p$, we denote by $\bar{f_p}\in\Fp[X]$ the polynomial obtained by reducing modulo $p$ all the coefficients of $f$. 

Furthermore, we define the following set of primes: 
\begin{equation}
\label{eq:stable p}
\cP_f =  \{p:~\bar{f_p} \text{ is dynamically irreducible over } \Fp \}.
\end{equation}
Motivated by~\cite[Question~19.12(a)]{BdMIJMST}, it is interesting to characterise 
polynomials $f\in\Q[X]$ for which the set $\cP_f$ is finite.

Clearly, if $f\in\Q[X]$ is not dynamically irreducible, then $\cP_f$ is a finite set
(consisting only of finitely many primes of ``bad reduction''). Furthermore, 
Jones~\cite[Conjecture~6.3]{Jon2} has conjectured that $x^2+1$ is dynamically 
irreducible over $\Fp$ if and only if $p=3$. 

However, there are examples of polynomials $f\in\Q[X]$ that are dynamically irreducible, 
but for which $\cP_f$ is a set of positive relative density. Indeed, one such example is 
$f(X)=(X-2)^2+2$, as seen in~\cite[Section~1.2]{MOS}.

It is generally expected that for a ``typical''  polynomial $f\in\Q[X]$   the set  $\cP_f$, even if   infinite, 
is quite sparse. 
For example, Ferraguti~\cite[Theorem~2.3]{Fer} gives a conditional result that if the size of the Galois group $\Gal\(f^{(n)}\)$  of $f^{(n)}$ is asymptotically close to its largest possible value then the set of  primes~\eqref{eq:stable p} has density zero. While this condition on 
the size of $\Gal\(f^{(n)}\)$  is very likely to be generically satisfied,  
 it may be difficult to verify it for concrete polynomials or find examples of such polynomials. 
 K{\"o}nig~\cite{Kon1,Kon2} has further restricted the class of polynomials for which the set  $\cP_f$ 
 is of positive density.

Recently, it has been shown~\cite{MOS} that for  a special class of polynomials which includes trinomials of the form $f(X)=aX^d+bX^{d-1}+c\in \Z[X]$ of even degree with $-b/a$ not being preperiodic under $f$, and hence,  
by~\cite[Lemma~2.11]{OstTra}, for almost all quadratic polynomials, the set $\cP_f$  is of relative density zero. 

More precisely,  for  $f \in \Z[X]$ and $Q\ge 2$, we define
$$
 P_f(Q)=\#\{p\in [Q,   2Q] \cap \cP_f\}. 
$$

Then, by~\cite[Theorem~1.2]{MOS}, if the derivative $f'$  of  $f\in \Z[X]$ is
of the form
$$
f'(X)= g(X)^2 (aX+b),  \qquad  g(X) \in \Z[X], \ a,b \in \Z, \ a \ne 0,
$$
and $\gamma=-b/a$ is not  pre-periodic (that is, the set $\{f^{(n)}(\gamma):~n =1, 2, \ldots\}$ is infinite),  then 
\begin{equation}\label{eq:MOS bound}
 P_f(Q)  \le \frac{Q }{\log Q} \cdot \frac{(\log \log\log\log Q)^{2+o(1)}} {\log\log\log Q}  , \qquad  \text{as}\  Q\to \infty.
\end{equation} 

It is important to emphasise that the above necessary conditions  are 
easily verifiable from the initial data.

Moreover,  it is also shown in~\cite[Theorem~1.4]{MOS} that 
under  the Generalised Riemann Hypothesis (GRH),   a stronger bound
\begin{equation}\label{eq:MOS bound GRH}
 P_f(Q)  \ll   \frac{Q }{\log Q}\cdot  \frac{1} {\log\log Q}  
\end{equation}
 holds; we refer to Section~\ref{sec:note} for some standard notations, such as
 the symbol `$\ll$'. 

The approach of~\cite{MOS} is based on a combination of several rather diverse
techniques: 
 \begin{itemize}
\item[(i)] effective results from Diophantine geometry~\cite{BEG}, 
\item[(ii)]  the square-sieve of Heath-Brown~\cite{H-B}, 
\item[(iii)]  a  refined bound of character sums over almost-primes~\cite{KonShp}. 
\end{itemize}

Here, we improve previous results and establish quite substantial 
improvements of the bounds~\eqref{eq:MOS bound} and~\eqref{eq:MOS bound GRH} under the assumption of the Quasi-Generalised Riemann 
Hypothesis with a parameter  $\sigma_0$, which we abbreviate as 
{\it Quasi-GRH$(\sigma_0)$\/}.  More precisely, we introduce the following:

\begin{definition} We say that the Dirichlet $L$-function $L(s,\chi)$ with a multipplicative character $\chi$ satisfies Quasi-GRH$(\sigma_0)$ if, for a fixed
	$\sigma_0\in[1/2,1)$, the real part of  every nontrivial zero $\rho$ of $L(s,\chi)$ satisfies
$$
	\Re \rho\leq \sigma_0.
$$
\end{definition}

We also recall the celebrated $abc$-conjecture of D.~Masser and J.~Oes\-terle (see~\cite[Section~1]{Lang} 
or~\cite[Conjecture~5.5.2.1]{Vojta1987}).

\begin{conj}\label{conj:ABC_for Q}
	For any $\varepsilon>0$, there exists $C_\varepsilon>0$ such that for any pairwise co-prime integers $a,b,c$ with $a+b=c$, we have 
$$
		\max\set{|a|,|b|,|c|}\le C_\varepsilon\prod_{\substack{p\mid abc\\p~\text{prime}}}p^{1+\varepsilon}.
$$
\end{conj}

 We also use a different input from Diophantine geometry which allows us to extend quite substantially 
 the class of polynomials covered by our results. Namely, we consider polynomials $f \in  \Z[X]$ of degree $d\ge 2$,
 whose derivative $f'$ is of the form 
 \begin{equation}\label{eq:extend_family_polynomial}
f'(X)=d a_d\cdot g(X)^2\cdot G(X),
\end{equation}
where $a_d\in \Z^*$ is the leading coefficient of $f$, the polynomials $g,G\in \Q[X]$ are monic, and $G$ is square-free, with some additional properties, 
which we outline below.

We note that (as in~\cite{MOS}) our results always apply to all generic quadratic polynomials. Indeed, by~\cite[Theorem 4]{ALOS}, most of quadratic integer polynomials are dynamically irreducible. Moreover, by~\cite[Lemma~2.11]{OstTra}, the critical point of a quadratic polynomial $aX^2+bX+c$ is not pre-periodic if and only if 
$4ac-b^2+2b\not\in\{0,-4,-8\}$. However,  our results also apply to some other polynomials, 
which are not covered by~\cite{MOS}.

Furthermore,
 assuming GRH  and  Conjecture~\ref{conj:ABC_for Q}, our results lead to an improvement 
 of~\eqref{eq:MOS bound GRH} with a power saving; see Corollary~\ref{cor:abc_GRH_Quadr}.

\subsection{Classes of polynomials}
\label{sec:poly class}

Let $\ovQ$ be the algebraic closure of $\Q$.
We recall that $\alpha \in \ovQ$ is called a {\it pre-periodic\/} point of $f$ is for some integers $n_0\ge 0$ and $t \ge 1$ we have $f^{(n)}(\alpha) = f^{(n+t)}(\alpha)$ for all integers $n \ge n_0$ (if one can take $n_0 = 0$, 
it is called {\it periodic\/}); otherwise $\alpha$ is a {\it wandering\/} point of $f$. 
We denote by $\PrePer(f)$  the set of all preperiodic points of $f$ in $\ovQ$.

For each polynomial whose derivative $f'$ is of the form~\eqref{eq:extend_family_polynomial}, we also define 
$$
	\cC_w(f)=\set{\alpha\in\ovQ\setminus \PrePer(f):~G(\alpha) = 0}.
$$
That is, $\cC_{w}(f)$ is the set of wandering critical points of $f$ of odd multiplicity.

We define the following classes of polynomials in $\Z[X]$, which we denote by $\sP$ and $\sP_0$:
\begin{itemize}
	\item [$\sP$:] $f\in \Z[X]$ of degree $d\ge 2$ such that there exists 
	$\gamma_0\in \mathcal{C}_w(f)$ with 
	$\mathcal{C}_w(f) \subseteq \set{f^{(n)}\(\gamma_0\):~n = 0,1,\ldots}$. 
	\item[$\sP_0$:]   $f\in \sP$ such that $0$  is  a pre-periodic point of  $f$. 
\end{itemize}

Obviously, all quadratic polynomials are in the class $\sP$ as well as 
 polynomials as in~\cite[Theorem~1.2 and Corollary~1.3]{MOS}. In particular, polynomials 
 of the form 
$$
f(X)=r(X-u)^d+s(X-u)^{d-1}+t\in \Z[X]
$$ 
with some $r,s,t,u \in \Z$, $r \ne 0$, of even degree $d$  such that 
$$\gamma=u-\frac{(d-1)s}{dr} 
$$
is not a pre-periodic point of $f$, belong also to the class $\sP$ 
(including the choice $s= 0$, that is, $f(X)=r(X-u)^d +t$).  

However, one can easily show that 
our new classes $\sP$ and $\sP_0$  contain polynomials, which are not covered by the results of~\cite{MOS}.
Indeed, we give examples of two infinite families of polynomials in $\sP$ and $\sP_0$, respectively, that are not covered by~\cite{MOS}. For every odd prime $p$, let 
$$
f_p(X)=X^3-3pX^2+2p \mand g_p(X)=X^2(X-p)^2+p.
$$
We show now that $f_p\in\sP$ and $g_p\in\sP_0$ for all odd primes $p$. Both $f_p$ and $g_p$ are Eisenstein polynomials with the prime $p$, and thus dynamical irreducible~\cite[Lemma 1.3]{Odoni}. We have
$$
f_p'(X)=3X(X-2p) \mand g_p'(X)=2X(X-p)(2X-p).
$$
The critical points of $f_p$, $0$ and $2p$, are wandering and lie in same orbit since $f_p(0)=2p$. Thus, one can take $\gamma_0=0$ and 
$$
\cC_w(f_p)=\{0,2p\}\subseteq \{f_p^{(n)}(0) :~n\ge 0\},
$$ 
proving that $f_p\in\sP$. Similarly, for $g_p$, we have $\cC_w(g_p)=\{p/2\}$ and the other critical points $0$ and $p$ are pre-periodic (indeed, $g_p(0)=p$ and $g_p(p)=p$). Moreover, 
$$
\cC_w(g_p)=\{p/2\}\subseteq \{g_p^{(n)}(p/2) :~n\ge 0\},
$$ 
and thus $g_p\in\sP_0$.

\subsection{Main results}
\label{sec:res}

We first  improve~\eqref{eq:MOS bound} for polynomials $f \in  \sP$. 

\begin{theorem}
\label{thm: P}
Let $f\in \sP$ be of degree $d\ge 2$. Assume Quasi-GRH$(\sigma_0)$ for some $\sigma_0\in [1/2,1)$. 
Then, one has
$$
\cP_f(Q)\ll  \frac{Q }{\log Q} \cdot \frac{1}{\(\log Q\)^{\eta_d}},
$$
where
$$
\eta_d = \frac{\log 2}{5\log d}.
$$
\end{theorem}

For polynomials $f\in \sP_0$, we obtain a much stronger bound with power saving.

\begin{theorem}\label{thm: P0}
Let $f\in \sP_0$ be of degree $d\ge 2$. Assume Quasi-GRH$(\sigma_0)$ for some $\sigma_0\in [1/2,1)$. 
Then, one has
\begin{equation} \label{eq:bound_P_0}
	\cP_f(Q)\ll \frac{Q }{\log Q}\cdot Q^{-\kappa_d(\sigma_0)},  
\end{equation}   
where 
$$
\kappa_d(\sigma_0) = \frac{(1 - \sigma_0) \log 2}{\log(2d^3)}.
$$
\end{theorem}

The difference between the bounds of   Theorems~\ref{thm: P} and~\ref{thm: P0}  
stems from the fact that for dynamically irreducible polynomials  from  $\sP$ and $\sP_0$, 
Lemmas~\ref{lem:window_nonsquare} and~\ref{lem:tail_nonsquare}  give the absence of squares in products from orbits of $\gamma_0$ of 
restricted and unrestricted lengths, respectively. Under Conjecture~\ref{conj:ABC_for Q}, we can establish a full analogue of 
Lemma~\ref{lem:tail_nonsquare}  for polynomials from $\sP$, see Lemma~\ref{lem:P tail_nonsquare ABC}, and thus 
extend Theorem~\ref{thm: P0} to polynomials from $\sP$.

\begin{theorem}\label{thm:abc_for P}Let $f\in \sP$ be of degree $d\ge 2$. 
Assume Quasi-GRH$(\sigma_0)$ for some $\sigma_0\in [1/2,1)$ 
and also assume that  Conjecture~\ref{conj:ABC_for Q}. Then, the bound in~\eqref{eq:bound_P_0} holds. 
\end{theorem}

In particular, Theorem~\ref{thm:abc_for P} immediately yileds:

\begin{cor}\label{cor:abc_GRH_Quadr}
Let $f\in \Z[X]$ be a quadratic polynomial with its critical point being wandering. 
Assume GRH and  Conjecture~\ref{conj:ABC_for Q}. Then, 
$$\cP_f(Q)\ll \frac{Q^{7/8} }{\log Q}.
$$
\end{cor}

\subsection{AI statements} Gemini Pro has been used to suggest Lemma~\ref{lem:window_nonsquare}, 
which is a generalisation of~\cite[Section~3.2]{MOS}, and ChatGPT Astra-6.2 to construct the classes of polynomials $f_p$ and $g_p$ on page 5. Although AI provided us with a proof outline for this result and examples, all details were fully verified and written by the authors. The rest of the results of this paper have been obtained without the use of AI tools.

\section{Preliminaries}

 \subsection{Notation, general  conventions and definitions}
\label{sec:note}

We use the Landau symbol $O$ and the Vinogradov symbol $\ll$. Recall that the
assertions $U=O(V)$ and $U \ll V$  are both equivalent to the inequality $|U|\le cV$ 
with some 
constant $c>0$ that may depend on the involved polynomial $f$
and the parameter $\sigma_0$ from Quasi-GRH$(\sigma_0)$.

For a  set $\cY$ (which in our case are  $\Q$, $\Z$, or $\Z_{\cS}$ for a finite set of places $\cS$ 
of $\Q$ including the Archimedean one), we denote by $\cY^*$ the set of non-zero elements in $\cY$ and by $\cY^\times$ we denote the set of units in $\cY$. 

Throughout the paper, $p$ always denotes a prime number. 
When we say that $u\in\Q$  is a square we mean that $u$ is a perfect square of another rational number. In particular, we use $\(\Q^*\)^2$ to denote th set of nonzero perfect
squares.

Given polynomials  $g,h\in\Q[X]$ we use $\Res{g,h}$ to denote their resultant.

We define the {\it Weil logarithmic height\/} of $a/b\in\Q$ as 
$$\h(a/b)=\max \{ \log |a|,\log|b|\},$$
with the convention $\h(0)=0$. 
 
We always assume that $Q$ is large enough so that various iterated logarithms are 
well-defined.

\subsection{Jacobi symbols and their sums}
For an odd integer  $n\geq 3$, $\left(\frac{\cdot}{n}\right)$ denotes the {\it Jacobi symbol\/}, which is identical to the {\it Legendre symbol\/}  if $n$ is prime.

The following bound is certainly  well-known and most likely the logarithmic factor 
can be improved. In the present form it is given by
Pilatte~\cite[Proposition~3.9]{Pil}  (see also~\cite[Lemma~2.4]{KST2}). 

\begin{lemma} \label{lem: CharSum QGRH}
	Assume Quasi-GRH$(\sigma_0)$ for some $\sigma_0\in[1/2,1)$. 
	Let $Q\geq 3$, and let $\chi$ be a primitive non-principal character of conductor at most $U$.  
	Then
	$$
	\left|\sum_{p\leq Q}\chi(p)\right| 
	\ll Q^{\sigma_0}\frac{(\log QU)^3}{\log Q} . 
	$$
\end{lemma}

We deduce the following consequence.
\begin{cor}
	\label{cor:Legendre-QGRH}
	Assume Quasi-GRH$(\sigma_0)$ for some $\sigma_0\in[1/2,1)$. 
	Let $Q\geq 3$ and let $R$ be a non-square integer. Then
$$
	\left| \sum_{Q \le p \le 2Q} \left(\frac{R}{p}\right) \right| \ll Q^{\sigma_0} \frac{(\log(Q|R|))^3}{\log Q}.
$$
\end{cor}

\begin{proof}
We  write $R=s u^2$ with a square-free integer $s$ and an arbitrary integer $u$. 
	Since $R$ is a non-square, $s\ne 1$. We set 
	$\widetilde s =s$ if $ s \equiv 1 \pmod 4$ and $\widetilde s = 4s$ otherwise. 
	It is well-known that the Kronecker symbol (see~\cite[Equation~(3.43)]{IwKow})
	$$
	m\mapsto \left(\frac{\widetilde s}{m}\right)_{\text{Kr}}
	$$
	is a primitive non-principal Dirichlet character with conductor $|\widetilde s| \le 4|R|$, 
	see~\cite[Exercise~6, Section~3.5)]{IwKow}.
	We have the following crude bound
	$$\left| \sum_{Q \le p \le 2Q} \left(\frac{R}{p}\right) - \sum_{Q \le p \le 2Q} \left(\frac{\widetilde s}{p}\right) \right|  \le  \sum_{\substack{Q \le p \le 2Q\\p \mid u}} 1 \ll \log |R|.
	$$
Lemma~\ref{lem: CharSum QGRH} now  implies the desired result.
	\end{proof}

\subsection{Properties of  some polynomial factorisation}  Let $ \Gal(\ovQ/\Q)$ be the absolute Galois group 
of $\Q$. 

Let $f \in  \Z[X]$ be of degree $d\ge 2$,
 whose derivative $f'$ is of the form~\eqref{eq:extend_family_polynomial}. With $G\in\Z[X]$ as in~\eqref{eq:extend_family_polynomial} and any $\sigma\in \Gal(\ovQ/\Q)$, we have $\sigma(G)=G$, where $\sigma(G)$ is the polynomial obtained from applying $\sigma$ to all coefficients of $G$. Moreover, for any positive $n$, one has 
$$
	\sigma\(f^{(n)}(\beta)\)=f^{(n)} \left(\sigma(\beta)\right)
$$
for any $\beta\in \ovQ$. Therefore, $\beta \in\ovQ$ is wandering (pre-periodic) for $f$ if and only if $\sigma(\beta)$ is wandering (pre-periodic).

Now, since $G\in \Q[X]$, we can factorize $G$ as follow:
\begin{equation}
	\label{eq:factor_G}
	G=G_\mathrm{pp}\cdot G_\mathrm{w}\in \Q[X],
\end{equation}
where all roots of $G_\mathrm{pp}$ are pre-periodic under $f$ and  all roots of $G_\mathrm{w}$ are wandering under $f$. Moreover, the sets of roots of $G_\mathrm{pp}$ and $G_\mathrm{w}$ are invariant under the action of any $\sigma\in \Gal(\ovQ/\Q)$.

We observe that all roots of $G_\mathrm{w}$ must be rational numbers. Indeed, by 
our assumption that $f\in \sP$, we may also assume that all roots of $G_\mathrm{w}$ are  of the form 
$\gamma_0, f^{(k_1)}\(\gamma_0\),\ldots,f^{(k_{r-1})}\(\gamma_0\)$,
with some integers $k_{r-1} > \ldots > k_1 \ge 0$. Hence, for any  $\sigma\in \Gal(\ovQ/\Q)$, there exists $k\ge 0$ such that $\sigma\(\gamma_0\)=f^{(k)}\(\gamma_0\)$. 
There also exists $m\ge 1$ such that $\sigma^m\(\gamma_0\)=\gamma_0$. This implies that $f^{(mk)}\(\gamma_0\)=\gamma_0$,  and since $\gamma_0$ is a wandering point  of $f$,  
this implies that $k=0$.  Thus $\sigma\(\gamma_0\)=\gamma_0$ and we get 
$\gamma_0\in\Q$, and as a result, all roots of $G_\mathrm{w}$ are rational numbers, that is, 
\begin{equation}\label{eq:root_of_G_w - Q}
	\gamma_0, f^{(k_1)}\(\gamma_0\),\ldots,f^{(k_{r-1})}\(\gamma_0\) \in \Q. 
\end{equation}

By the above argument, one can factor $G_\mathrm{w}$ over $\Q$ as 
\begin{equation}\label{eq:factorize_Gw}
	G_\mathrm{w}(X)=\prod_{k\in \cW}\left(X-f^{(k)}\(\gamma_0\)\right),
\end{equation}
with
 \begin{equation}
\label{eq:index of roots of G_w}
\cW=\set{0,k_1,\ldots,k_{r-1}}.
\end{equation}

We now record the following, essentially trivial, property that facilitates the proof of 
Lemmas~\ref{lem:window_nonsquare} and~\ref{lem:tail_nonsquare}.

\begin{lemma} \label{lem:W_prop}
Let $\cW$ be as in~\eqref{eq:factorize_Gw} and~\eqref{eq:index of roots of G_w}
and let $\cJ \ne \emptyset$ be a finite set of 
integers $j \ge 2$. Let $\cE$ 
$$
\cE=\set{e:~ e = j+k \ \text{for an odd number of pairs}\ (j,k) \in\cJ \times \cW}.
$$ 
Then, $\cE$ is non-empty and
$$
\min \cE=\min \cJ \mand  \max \cE\le \max \cJ+k_{r-1}.
$$
\end{lemma}

\begin{proof}
Since $0 \in \cW$, we clearly have $ \min \cW + \min \cJ= \min \cJ \in \cE$. The upper bound is obvious. 
\end{proof} 

\subsection{Length of polynomials}

We define the {\it length\/} $\sL(G)$ of a polynomials 
$G(X) = A_0 X^m + \ldots + A_m \in \C[X]$ as 
$$
\sL(G)= \max\set{2, |A_0|+\ldots+ |A_m|}.
$$ 

We need a simple result about the behaviour of lengths under composition.
 
\begin{lemma}\label{lem:Length}
For
$$
G(X)= A_0 X^m + \ldots + A_m , \, H(X)= B_0X^n + \ldots + B_n \in \C[X], 
$$
we have 
$$
\sL(GH)  \le  \sL(G)\sL(H) \mand 
\sL(G(H)) \le \sL(G) \sL(H)^m.
$$
\end{lemma}

\begin{proof}
We first establish a bound on $\sL(GH)$.
If $\sL(GH) = 2$ then trivially we have $\sL(GH) = 2 \le 4 \le \sL(G)\sL(H)$. Otherwise, 
\begin{align*}
\sL(GH)&=\sum_{k=0}^{m+n} \left|\sum_{i+j=k} A_i B_j\right| \le \sum_{k=0}^{m+n} \sum_{i+j=k} |A_i||B_j| \\
		&= \sum_{i=0}^{m} |A_i| \sum_{j=0}^{n} |B_j|  \le  \sL(G)\sL(H),
\end{align*}
which proves the desired bound for $\sL(GH)$. 

Next, if $\sL(G(H)) = 2$ then again the bound for  $\sL(G(H))$ is trivial. 
We now note that by the triangle inequality, we have $$\sL(H_1 + H_2) \le \sL(H_1) + \sL(H_2)$$ 
for any two polynomials $H_1, H_2 \in \C[X]$,  and from the  bound on $\sL(GH)$, we also have  
$$\sL(H^j) \le \sL(H)^j,\  j =1, 2, \ldots.$$
Hence, if $\sL(G(H)) > 2$, separating the constant term  we derive
\begin{align*}
\sL(G(H))& \le   |A_0| + \sum_{j=1}^{m} |A_j| \sL(H^j)  \\
& =  |A_0|  +  \sum_{j=1}^m |A_j| \sL(H)^j \le \sL(G) \sL(H)^m,
\end{align*}
which concludes the proof. 
\end{proof}

 \subsection{Squares modulo $\cS$-units}
For a prime $p$, let $\nu_p(\alpha)$ denote the $p$-adic order of $\alpha \in \Q^*$.
  Given a finite set of primes  $\cS$ of $\K$,
we say that  $\alpha \in \Q^*$ is an $\cS$-integer if $\nu_p(\alpha) \ge 0$ 
for any   $p \not \in \cS$. 
Furthermore, we say that $u \in \Q^*$ is an $\cS$-unit if $\nu_p(u) = 0$ 
for any $p \not \in \cS$. 

We also define 
$\Z_\cS$ to be the ring of $\cS$-integers and $\Z_\cS^\times$ to be the group of $\cS$-units.

\begin{lemma}\label{lem:1st_factor}
Let $\cS$ be a finite set of primes. Let $\alpha,\beta_1,\ldots,\beta_r,\vartheta\in \Z_\cS$ be non-zero and let $u,s_1,\ldots,s_r\in \Z_\cS^{\times}$ be such that
$$
		\alpha\prod^r_{i=1}\left(\alpha\beta_i+s_i\right)=u\vartheta^2.
$$
	Then $\alpha=\widetilde{u}a^2$ for some $\widetilde{u}f\in \Z_\cS^\times$ and  $a\in \Z_\cS^*$. 
\end{lemma}

\begin{proof}
	It is easy to see that for any $p \notin \cS$, if $\nu_p(\alpha)>0$ then $\nu_p(\alpha\beta_i+s_i)=0$ for any $1\le i\le r$. Hence the above relation implies that $\nu_p(\alpha)=2\nu_p(\vartheta)$, which means that $\nu_p(\alpha)$ is even. The result now follows.
\end{proof}

We also need the following effective result of B{\'e}rczes,   Evertse and Gy\H{o}ry~\cite[Theorem~2.2]{BEG}, which bounds the height of $\cS$-integer solutions 
to a hyperelliptic equation, see also~\cite{BBGMOS}.  We present it in the form needed for the proof of 
Theorems~\ref{thm: P} and~\ref{thm: P0}. In particular, we formulate
it only over $\Q$, while the original result applies to arbitrary number fields.
 

For a finite set of primes  $\cS$, we define
$$
Q_\cS=\prod_{p\in \cS} p.
$$

\begin{lemma}\label{lem:BEG} 
	Let $F(X) = a_0X^D + \ldots + a_D\in \Z_\cS[X]$ be a polynomial of degree $D\geq 3$ without multiple zeros, and let $b\in\Z_\cS$ 
	be  nonzero. 
	If $x,y\in \Z_\cS$ are solutions to the equation
	$$
	F(x)=by^2,
	$$
	then
	$$
	\h(x),\h(y)\leq (4D(s+1))^{212D^4 (s+1)} Q_S^{20 D^3} \exp(50D^4\widehat{h}),
	$$where   $s=\#\cS$ and
	$$\widehat{h} = \max\!\left\{ 1,\, \h(b),\, \max_{0 \le i \le D} \h(a_i) \right\}.$$
\end{lemma}

We remark that we use $s+1$ in Lemma~\ref{lem:BEG} rather than $s$ 
(as in~\cite[Theorem~2.2]{BEG}) since we have not 
included in $\cS$ the unique Archimedean valuation.


For any non-negative integer $t$ and for each $\emptyset \ne \cK\subseteq \{0,\ldots,t\}$ 
we define 
$$
F_\cK(X) = \prod_{k\in \cK}f^{(k)}.
$$

\begin{cor}
	\label{cor:BGH_b_unit}Let $\cS$ be a finite set of primes and let $f\in \Z[X]$ be a dynamically irreducible polynomial of degree $d\ge 2$.  For each $\emptyset \ne \cK\subseteq \{0,\ldots,t\}$ such that $\deg F_\cK \ge 3$, if 
\begin{equation}\label{eq:S_equation product}
F_\cK(x)=vy^2, \qquad x,y\in \Z_\cS, \ v\in \Z_\cS^\times,
	\end{equation}  
then
$$
	\h(x)\le \exp(c_0d^{5t})
$$
for some positive number $c_0$ depending only on $f$ and $\cS$.
\end{cor}

\begin{proof} Clearly $\Z_\cS^\times/(\Z_\cS^\times)^2$ is a finite group. 
	Let $\cB$ be a set of representatives of all cosets of $\Z_\cS^\times/(\Z_\cS^\times)^2$. 
	The equation~\eqref{eq:S_equation product} can be written as 
	$$
	F_\cK(x)=bz ^2,\qquad x,z\in \Z_\cS, \ b\in \cB.
	$$ 
	
Using Lemma~\ref{lem:Length}, by induction on $k=1, 2, \ldots$, we obtain 
$$
\sL\(f^{(k)}\) \le \sL(f)^{(d^k - 1)/(d - 1)},
$$ 
Hence, 
\begin{equation}
\label{eq:L(prod iter)}
\sL\(F_\cK(x)\) \le   \prod_{k\in \cK} \sL(f)^{(d^k - 1)/(d - 1)} \le  \prod_{k\in \cK} \sL(f)^{d^k}  
\le  \prod_{k=0}^t \sL(f)^{d^k}  \le  \sL(f)^{2d^t}  .
\end{equation}
For  $d_\cK=\deg F_\cK$ we have 
$$
3\le d_\cK  \le  \sum_{k=0}^{t}d^k\le 2d^t.
$$
Since $f$ is dynamically irreducible over $\Q$ and $d \ge 2$, the polynomial $F_\cK$ is a product of irreducible polynomials
of distinct degrees and thus does not have multiple roots.
Furthermore,  writing 
$$F_\cK(X) =\sum_{j=0}^{d_\cK}b_jX^j
$$
 and using~\eqref{eq:L(prod iter)}, we see that 
$$
 \max_{0\le j\le d_\cK}|b_j|\le \sL(F_\cK)\le  \sL(f)^{2d^t},
$$
which implies
$$
\max_{0\le j\le d_\cK}\h(b_j)=\max_{0\le j\le d_\cK}\log \max\set{1,|b_j|}\le 2d^t \log \sL(f). 
$$
Finally, by applying Lemma~\ref{lem:BEG} and making use of the fact that $\widehat{h}\ll d^t$ in this case, we conclude the proof.
\end{proof}

\section{Square products of  iterations}

\subsection{Resultants with iterations}
We first recall the following necessary condition for  a polynomial 
to be dynamically irreducible over a finite field of 
odd characteristic~\cite[Corollary~3.3]{GNOS}.

\begin{lemma}
\label{lemma:stab}
Let $q$ be an odd prime power, and let $f\in\F_q[X]$ be a dynamically irreducible polynomial 
 of degree $d\geq  2$ with leading coefficient $a_d$, non-constant derivative 
 $f'$, $\deg f'=k\le d-1$. 
  Then the following properties hold: 
 \begin{enumerate}
 \item if $d$ is even, then $\Disc{f}$ and $a_d^k \Res{f^{(n)},f'}$, $n\geq 2$, are non-squares in $\Fq$,  
 \item if $d$ is odd, then $\Disc{f}$ and $(-1)^{(d-1)/2}a_d^{(n-1)k+1} \Res{f^{(n)},f'}$, $n\geq 2$, are squares in $\Fq$. 
   \end{enumerate}
\end{lemma}

Given a dynamically irreducible polynomial $f\in \Z[X]$, writing 
$$
	f(X)=a_dX^d+\ldots+a_1X+a_0,
$$
we define 
\begin{equation} 
\label{eq:D_f set}
\cD_f=\left\{p:~p\mid 2da_d \right\}.
\end{equation}   
We also define 
\begin{equation} \label{eq:u_n}
	u_n=\begin{cases}
		a_d\Res{f^{(n)},f'}&, \textrm{ if $d$ is even,}\\
		(-1)^{(d-1)/2}a_d\Res{f^{(n)},f'}&,	\textrm{ if $d$ is odd,}	\end{cases}
\end{equation} 
for any $n\ge 2$.
 We make use of Lemma~\ref{lemma:stab} to derive the following: 

\begin{lemma}
	\label{lem:L_sym of B_n} Let $f\in \Z[X]$ and let $p\in\cP_f\setminus\cD_f$,
	 where $\cP_f$ is defined by~\eqref{eq:stable p} and $\cD_f$ by~\eqref{eq:D_f set}. Then, for any $n\ge 2$, one has
$$
\left(\frac{u_n}{p}\right)=(-1)^{d+1}.
$$
\end{lemma}

\begin{proof} For each $p\in \cP_f\setminus \cD_f$, $f^{(n)}$ is irreducible modulo $p$, and thus $u_n$ is none-zero in $\F_p$. Moreover, since $p \not\in \cD_f$, we have  $\deg f'=d-1$ and $p$ is odd.

If $d$ is even, Lemma~\ref{lemma:stab}  implies that $a_d^{d-1}\Res{f^{(n)},f'}$ is a non-square modulo $p$. From the equality  $a_d^{d-1}\Res{f^{(n)},f'}=a_d^{d-2}u_n$ and the fact that $d-2$ is even, we obtain that $u_n$ is a non-square modulo $p$, and whence one has 
$$
\left(\frac{u_n}{p}\right)=-1 = (-1)^{d+1}.
$$

 If $d$ is odd, then, by Lemma~\ref{lemma:stab}, 
 $$
 (-1)^{(d-1)/2}a_d^{(n-1)(d-1)+1}\Res{f^{(n)},f'}=a_d^{(n-1)(d-1)}u_n
 $$
 is a square modulo $p$. Since $d-1$ is even, this implies that $u_n$ is also a square modulo $p$. Thus, we have 
 $$
\left(\frac{u_n}{p}\right)=1 = (-1)^{d+1}, 
$$
which concludes the proof.	 
\end{proof}

We also recall the following estimate on the size of iterates; see~\cite[Lemma~2.8]{MOS}. 

\begin{lemma}
	\label{lem:res height}
	Let $f\in\Q[X]$ be a polynomial of degree $d\ge 1$. Then, for any $n\ge 1$, we have
$$
		\h\(\Res{f^{(n)},f'}\)\ll d^n.
$$
\end{lemma}

From Lemma~\ref{lem:res height}, we have the following bound for $\log|u_n|$.

\begin{cor}\label{cor:bound_log un}
	Let $f\in \sP$ of degree $d\ge 2$. Then, for any integer $n\ge 2$, one has
$$
\log\max\{1,|u_n|\} \ll  d^n,
$$
where $u_n$ is defined by~\eqref{eq:u_n}.
\end{cor}

\subsection{Square products of  iterations of polynomials from $\sP$ and $\sP_0$}
We now establish our main new ingredients, which are based on some 
ideas from~\cite[Section~3.2]{MOS}.  We recall the representations~\eqref{eq:extend_family_polynomial}  
and~\eqref{eq:factor_G}. We set 
\begin{equation}
\begin{split}
\label{eq:S}
\cS&=\bigl\{p\text{ is prime}:~\nu_p\(da_d\) \ne 0 \text{ or }\\
&\qquad\qquad\qquad\qquad \nu_p\(\Res{f^{(n)},G_\mathrm{pp}}\)\ne 0,\text{ for some }n\ge 2
\bigr\}.
\end{split}
\end{equation}
We note that the set $\cS$ is finite. To see this it suffices to prove that 
$\set{\Res{f^{(n)},G_{\textrm{pp}}}:~n\ge 2}$ is finite. Indeed, we have 
$$
		\Res{f^{(n)},G_{\textrm{pp}}} = (-1)^{d^n \deg G_{\mathrm{pp}}} \prod_{G_{\mathrm{pp}}(\beta)=0} f^{(n)}(\beta),
$$
and from the fact that every root $\beta$ of $G_{\mathrm{pp}}$ is pre-periodic, we obtain the finiteness of $\mathcal{S}$.

\begin{lemma} \label{lem:square_class} 
Let $f\in\sP$ be a dynamically irreducible polynomial of degree $d$. 
Then, with the set $\cS$ defined by~\eqref{eq:S}, for any $n\ge 2$, we have 
$$
		u_n=\eta_nz_n^2\prod_{k\in \cW}f^{(n+k)}\(\gamma_0\)
$$
 with $\eta_n\in \Z_\cS^\times$, $z_n\in \Z_\cS^*$, and where $\cW$ 
 is defined by~\eqref{eq:index of roots of G_w} and $u_n$ by~\eqref{eq:u_n}.
\end{lemma}

\begin{proof}
Using the multiplicativity of the resultant with respect to each component, we first have 
\begin{align*}
&\Res{f^{(n)},f'}\\
& \qquad =  \Res{f^{(n)},da_d} \Res{f^{(n)},g}^2 \Res{f^{(n)},G_\mathrm{pp}} \Res{f^{(n)},G_\mathrm{w}}\\
& \qquad =(da_d)^{d^n}\Res{f^{(n)},g}^2\Res{f^{(n)},G_\mathrm{pp}}(-1)^{d^n r}\prod_{k\in \cW}f^{(n)}\left(f^{(k)}\(\gamma_0\)\right)\\
& \qquad = (-1)^{d^n r} (da_d)^{d^n}\Res{f^{(n)},g}^2\Res{f^{(n)},G_\mathrm{pp}}\prod_{k\in \cW}f^{(n+k)}\(\gamma_0\),
	\end{align*} 
where $r = \# \cW$.

Setting $z_n=\Res{f^{(n)},g} \in \Z_\cS$ and 
$$
\eta_n= (-1)^{d^nr}(da_d)^{d^n}\Res{f^{(n)}, G_\mathrm{pp}} \times \begin{cases}
	a_d,&d\text{ is even,}\\(-1)^{(d-1)/2}a_d,&d\text{ is odd,}
	\end{cases}
$$ 
we have the desired representation of $u_n$. However it remains to show that $z_n\ne0$ and $\eta_n\in \Z_\cS^\times$
for some finite set $\cS$ of primes, depending only on $f$. 
	
If $z_n=0$, then, since $g^2\mid f'$, this implies that $f^{(n)}$ and $f'$ have a common root, 
which is impossible by our assumption of dynamical irreducibility of $f$. Thus $z_n\in \Z_\cS^*$.
	
Similarly, we have  $\Res{f^{(n)},G_\mathrm{pp}}\ne 0$, and this implies that $\eta_n\ne0$, which completes the proof. 	
	
\end{proof}

First, we investigate squares in certain subset products of orbits of 
polynomials from $\sP$. That is, we show that 
\begin{equation} 
\label{eq:prod u_n []}
\prod_{n\in \cJ}u_n\notin \(\Q^*\)^2, 
\end{equation} 
for  large  sets $\cJ$.

\begin{lemma}\label{lem:window_nonsquare}
Let $f\in \sP$ be a dynamically irreducible polynomial of degree $d\ge 2$. Then, there exist positive constants  $N_0$ and  $A_0$ depending only on $f$, such that for any $N\ge N_0$ and for  
$$
t_N=\left\lfloor \frac{\log N}{5\log d}-A_0\right\rfloor\ge 0,
$$
 we have~\eqref{eq:prod u_n []} for any nonempty subset $\cJ \subseteq \set{N,N+1,\ldots ,N+t_N}$.
\end{lemma}

\begin{proof} Since $f\in \sP$, there exists a critical point $\gamma_0$ that is wandering. Therefore,  from~\cite[Equation~(3.8)]{SilvermanADS}, there exist positive numbers $c_1$ and $N_1$ depending only on $f$ such that 
$$
\h\(f^{(k)}\(\gamma_0\)\)\ge c_1d^k
$$ 
for any $k\ge N_1$.
	
Let $\cS$ be defined by~\eqref{eq:S}. Since $\gamma_0 \in\Q$, see~\eqref{eq:root_of_G_w - Q}, and $\cS$ contains all prime divisors of $da_d$, we have $\gamma_0\in\Z_\cS$. Moreover, since $f$ is dynamical irreducible, $f^{(j)}(\gamma_0)\ne 0$ for all $j\ge 1$.

Let $\cW$ be as in~\eqref{eq:index of roots of G_w} and let $c_0$ be as in Corollary~\ref{cor:BGH_b_unit}. Then we define the following quantities that depend only on $f$:
$$
	c_2=c_0d^{5(k_{r-1}+2)} \mand c_3=c_1/d^2, 
$$
and then set 
\begin{align*}
A_0 &= \max\left\{ 1,\ \frac{1}{5\log d}\log\!\left(\frac{2  c_2}{\log d}\right) \right\},\\
N_0& = \max\left\{ N_1 + 2,\fl{ \frac{-2\log c_3}{\log d}} + 1,\ \rf{\exp(5 A_0 \log d)}\right\}.
\end{align*}  
By definition, we have $A_0 \ge 1$, $N_0 \ge 2$ and 
\begin{equation} 
\label{eq:C_3 and C prop}
c_2 d^{-5A_0} \le 0.5 \log d. 
\end{equation} 
Moreover, for any $N\ge N_0$, we have $t_N\ge 0$ and 
\begin{equation} \label{eq:C'prop}
N \log d + \log c_3 > 0.5 N \log d > 0. 
\end{equation} 
	
For any $N\ge N_0$ with $t_N\ge 0$, let $\cI_N=\set{N,\ldots, N+t_N}$. Suppose, 
that there exists a non-empty set $\cJ\subseteq \cI_N$ such that~\eqref{eq:prod u_n []}
fails.  Then, writing $u_n$ as in Lemma~\ref{lem:square_class}, we have 
\begin{equation} \label{eq:P_class_relation}
		\prod_{n \in \cJ}\prod_{k\in \cW}f^{(n+k)}\(\gamma_0\)=v z^2
	\end{equation} 
with $v\in \Z_\cS^\times$ and $z\in \Z_\cS^*$.

	Let $\cE$ be the subset of the multiset $\set{n+k:~n\in \cJ,\ k\in \cW}$ containing all elements occurring an odd number of times. Then, the equation~\eqref{eq:P_class_relation} 
becomes 
\begin{equation} \label{eq:1st_relation}
\prod_{e\in \cE}f^{(e)}\(\gamma_0\)=v y^2.
 	\end{equation} 
Since $v\in\Z_\cS^\times$ and $f^{(e)}\(\gamma_0\)\in\Z_\cS^*$ for all $e\in \cE$, we have $y\in \Z_\cS^*$.	
By Lemma~\ref{lem:W_prop}, we have $\cE \ne \emptyset$ and
\begin{align*}
&\min \cE = \min \cJ \ge N \ge N_0 \ge N_1 + 2, \\
& \max \cE \le \max \cJ + k_{r-1} \le N + t_N + k_{r-1}.
\end{align*}

Applying Corollary~\ref{cor:BGH_b_unit} to $f$ with $t=t_N+k_{r-1}+2$ and $\cK=\set{j-m+2:~j\in \cE}$, 
where $m = \min \cE $, we derive
$$
	\h(\beta)\le \exp(c_0d^{5t})=\exp\left(c_2d^{5t_N}\right), 
$$
where $\beta=f^{(m-2)}\(\gamma_0\)\in \Z_\cS$. Since $m-2\ge N-2\ge N_1$, we have 
$$
	\h(\beta) = \h\(f^{(m-2)}\(\gamma_0\)\) \ge c_1 d^{m-2} \ge c_1 d^{N-2} = c_3  d^N.
$$
These inequalities imply that 
$$
N \log d + \log c_3 \le \log \h(\beta) \le c_2 d^{5 t_N}.
$$
Furthermore, the definition of $t_N$ guarantees that $d^{5 t_N} \le N d^{-5A_0}$, and combining with~\eqref{eq:C_3 and C prop}, this gives 
$$
N \log d + \log c_3 \le c_2 N d^{-5A_0} \le 0.5N \log d,
$$
which contradicts~\eqref{eq:C'prop}.
\end{proof}

We now establish a much stronger version of Lemma~\ref{lem:window_nonsquare}
for polynomials from $\sP_0$.

 \begin{lemma}
 \label{lem:tail_nonsquare}
	Let $f\in \sP_0$ be a dynamically irreducible 
polynomial of degree $d\ge 2$. Then there exists $N_0$ depending on $f$ such that
 we have~\eqref{eq:prod u_n []} for any nonempty finite subset $\cJ  \subseteq\set{n \in \Z:~n \ge N_0}$. 
 \end{lemma}

 \begin{proof} Let $\cS$ be defined as in~\eqref{eq:S} and enlarge it to include as well all $p$ 
 such that $f^{(k)}(0)\in \Z_\cS^\times$ for any $k\ge 1$.
 Note that $\cS$ depends only on $f$, $f^{(n)}\(\gamma_0\)\in \Z_\cS$ for any $n\ge 0$, 
and $\cS$ is finite as $0$ is pre-periodic under $f$. 
 	
 We now consider the family of equations 
$$
 f^{(2)}(x)=vy^2, \qquad x,y \in \Z_\cS,  
$$ 
parametrised by $v\in \Z_\cS^\times$. 
 Since $\cS$ depends only on $f$, by applying Corollary~\ref{cor:BGH_b_unit} to 
$f$ with $t=2$ and $\cK=\{2\}$, there exists $H_0$ depending only on $f$ such 
that each solution of any equation satisfies that $\h(x)\le H_0$.
 	
 	Since $\gamma_0$ is wandering, by the Northcott theorem (see, for example,~\cite[Theorem~3.7]{SilvermanADS}), the set $\cN=\set{n\ge 2:~\h\left(f^{(n-2)}\(\gamma_0\)\right)\le H_0}$ is finite. Let 
$$
N_0=\max\left\{\{1\}\cup \cN \right\} + 1.
$$ 
Then $N_0\ge 2$. We now prove $N_0$ satisfies the desired condition.
 
 Suppose that there exists a non-empty set $\cJ \subseteq\set{n \in \Z:~n \ge N_0}$ such that~\eqref{eq:prod u_n []}
fails.  Then, exactly as in the proof of Lemma~\ref{lem:window_nonsquare} we obtain~\eqref{eq:1st_relation} with $\cE$ as in  Lemma~\ref{lem:W_prop}.
 	
 We now set $ m = \min \cE$ and $\alpha=f^{(m)}\(\gamma_0\)$.  By Lemma~\ref{lem:W_prop}, one has $m=\min\cJ\ge 2$. Let 
$\widetilde \cE= \cE - m = \set{e-m:~e\in \cE}$. Writing $f^{(e)}(X)=Xg_e(X)+f^{(e)}(0)$, we see that~\eqref{eq:1st_relation} implies that 
$$
 		\alpha \prod_{e\in \widetilde \cE\setminus\set{0}}\left(\alpha g_e(\alpha)+f^{(e)}(0)\right)=vy^2.
$$
 	By Lemma~\ref{lem:1st_factor}, it yields that $f^{(m)}\(\gamma_0\)=\alpha=\widetilde{u} a^2$ with $\widetilde{u}\in \Z_\cS^\times$
and  $a\in \Z_\cS$.  Since $f^{(m)}\(\gamma_0\)=f^{(2)}\left(f^{(m-2)}\(\gamma_0\)\right)$ (we recall that $m \ge 2$) 
it follows from the above that
$$ 
\h(f^{(m-2)}\(\gamma_0\))\le H_0,
$$
which means that $m< N_0$ and contradicts the fact that
by  Lemma~\ref{lem:W_prop} we have $m=\min \cE = \min \cJ  \ge N_0$.  
 \end{proof}
 
 We now recall the definition of being {\it dynamically ramified at $0$\/}.
 
 	\begin{definition}
 	Let $f\in \Q[X]$ be a polynomial of degree $d\ge 2$. Then $f$ is called \textit{dynamically ramified} at $0$ if there are at most finitely many $\gamma \in \overline{\Q}$ such that $f^{(n)}(\gamma)=0$ with $e_{f^{(n)}}(\gamma)=1$ for some integer $n\ge 1$, 
	where $e_{f^{(n)}}(\gamma)$ denotes the multiplicity of $\gamma$ as a root of $f^{(n)}$. 	\end{definition}

We also record~\cite[Corollary~1.4]{Gratton2013} in the following form that is necessary for our argument.

	\begin{lemma}\label{lem:Grat}
Assume Conjecture~\ref{conj:ABC_for Q} holds. Let $f\in \Q[X]$ be  of degree $d\ge 2$, which is not dynamically ramified at $0$, and let $\alpha\in \Q$ be a wandering point of $f$ such  that 
	\begin{equation} \label{eq:0 in Orb}
f^{(n)}(\alpha) \ne 0, \qquad n =0,1, \ldots.
\end{equation}
Then for any sufficiently large $n$, there exists $p$ such that $\nu_p(f^{(n)}(\alpha))=1$ and $\nu_p(f^{(m)}(\alpha))=0$ for all $1\le m<n$.
	\end{lemma}
	
\begin{proof}The statement follows almost directly from~\cite[Corollary~1.4]{Gratton2013}. Indeed,~\cite[Corollary~1.4]{Gratton2013} shows the existence of primes $p$ such that $\nu_p(f^{(n)}(\alpha))=1$ and $\nu_p(f^{(m)}(\alpha))\le 0$ for all $1\le m<n$. Since $\alpha$ is fixed, and there are finitely many primes that divide the denominators of the coefficients of $f$ and $\alpha$ that can be primitive divisors, we conclude the proof.	
\end{proof}

We now prove that, under Conjecture~\ref{conj:ABC_for Q},  Lemma~\ref{lem:tail_nonsquare} holds for polynomials in $\sP$.

\begin{lemma} \label{lem:P tail_nonsquare ABC}
Let $f\in \sP$ be a dynamically irreducible polynomial of degree $d\ge 2$. 
Assume Conjecture~\ref{conj:ABC_for Q} holds. Then there exists $N_0$ 
depending on $f$ such that~\eqref{eq:prod u_n []} holds for any nonempty 
finite subset $\cJ  \subseteq\set{n \in \Z:~n \ge N_0}$. 		
\end{lemma}

\begin{proof} Let $\cS$ be defined by~\eqref{eq:S}.  
Trivially, $\cS$ is finite depending only on $f$, and $f^{(n)}(\gamma_0)\in \Z_\cS$ for all $n\ge 0$.

Since $f\in \mathscr{P}$ is dynamically irreducible over $\Q$, we immediately conclude that $f^{(n)}$ has no multiple roots for each integer $n$. It implies that $e_{f^{(n)}}(\gamma)=1$ for all $n$ and all roots $\gamma$ of $f^{(n)}$ in $\overline{\Q}$. All $f^{n}$ are irreducible polynomials of distinct degrees and hence have disjoint sets of roots. Hence, $f$ is not dynamically ramified at $0$.

Furthermore, let $\alpha=f(\gamma_0)$. Then, since by~\eqref{eq:root_of_G_w - Q}  we have  $\gamma_0 \in \Q$, 
the dynamical irreducibilty of $f$  implies~\eqref{eq:0 in Orb}. 
Thus, the conditions of Lemma~\ref{lem:Grat} are satisfied  and thus there exists $N_0\ge 2$ depending only on $f$, 
such that for any sufficiently large $M\ge N_0$, there is a prime $p_M$ such that $p_M \notin \cS$ and 
 \begin{equation} \label{eq:ppd_Grat}
\nu_{p_M}\!\left(f^{(M)}(\gamma_0)\right)=1\quad \text{and}\quad \nu_{p_M}\!\left(f^{(m)}(\gamma_0)\right) = 0, \  2\le m<M.
\end{equation} 

We now show that $N_0$ satisfies the desired property. Suppose that there exists a finite nonempty subset $\cJ \subseteq \set{n \in \Z :~ n \ge N_0}$ such that~\eqref{eq:prod u_n []} fails. Exactly as in the proof of Lemma~\ref{lem:window_nonsquare}, we obtain
	\begin{align}\label{eq:2st_relation}
		\prod_{e\in \cE} f^{(e)}(\gamma_0) = v y^2
	\end{align}
	with $v\in \Z_\cS^\times$, $y\in \Z_\cS^*$, and $\cE$ being the subset of the multiset \begin{align*}
		\set{n+k :~ n\in \cJ,\ k\in \cW}
	\end{align*} consisting of all elements occurring an odd number of times.

By Lemma~\ref{lem:W_prop} (and since the largest element $\max \cJ + k_{r-1}$ of the multiset occurs with multiplicity $1$), we have $\cE \ne \emptyset$ and
$$
M = \max \cE = \max \cJ + k_{r-1} \ge \min \cJ \ge N_0 \ge 2.
$$
	Let $p = p_M \notin \cS$ be the prime given by~\eqref{eq:ppd_Grat}. For every $e \in \cE \setminus \set{M}$, we have $2 \le N_0 \le e < M$. Since $f^{(e)}(\gamma_0) \in \Z_\cS$ and $p \notin \cS$, we have $\nu_p\!\left(f^{(e)}(\gamma_0)\right) \ge 0$; combining this with~\eqref{eq:ppd_Grat} yields $\nu_p\!\left(f^{(e)}(\gamma_0)\right) = 0$. Moreover, $\nu_p(v) = 0$ because $v \in \Z_\cS^\times$ and $p \notin \cS$. Taking the $p$-adic valuation of both sides of~\eqref{eq:2st_relation}, we obtain
$$
1 = \nu_p\!\left(f^{(M)}(\gamma_0)\right) = \nu_p\!\left(\prod_{e\in \cE} f^{(e)}(\gamma_0)\right) = \nu_p(v) + 2\nu_p(y) = 2\nu_p(y),
$$
which is a contradiction. Therefore, we conclude the proof. 
\end{proof}

\section{Proofs of the main results}
\subsection{Reduction to bounds of character sums}
We first consider $f\in \mathscr{P}$ and 
recall $\cD_f$ as in~\eqref{eq:D_f set}.
It is convenient to define 
$$
\cP_f^* = \cP_f\setminus \cD_f.
$$
Given a finite set $\cI \subseteq \set{n \in \Z:~n \ge 2}$, we define
$$
\su_\cI=\prod_{n\in \cI}u_n 
$$
(with the usual convention that the empty product is equal to $1$, that is, $\su_\emptyset = 1$).
Furthermore, for a prime $p$ and a subset $\cI$ as above, we define
\begin{equation} 
\label{eq:def_WI(q)}
W_\cI(p)=\prod_{n\in \cI}\left(1+(-1)^{d+1}\left(\frac{u_n}{p}\right)\right).
\end{equation}   
Clearly, $W_\cI(p)\ge 0$ for any prime $p$, while by Lemma~\ref{lem:L_sym of B_n} 
we have  $W_\cI(p)=2^{\# \cI}$ for $p\in\cP_f^*$.
Therefore, 
\begin{equation} \label{eq:P_fandsum}
	\#\mathcal{P}_f(Q)\le \#\cD_f+2^{-\# \cI}\sum_{Q\le p\le 2Q}W_\cI(p).
\end{equation}

The product in~\eqref{eq:def_WI(q)} can be expressed in the following way:
$$
 \sum_{\cJ \subseteq \cI} 
  \( \prod_{n \in \cJ} (-1)^{d+1} \(\frac{u_n}{p}\) \)
 = \sum_{\cJ \subseteq \cI} \( (-1) ^{(d+1)\# \cJ}\prod_{n \in \cJ} \(\frac{u_n}{p}\)\),
$$
and whence, we obtain the following expression:
$$
W_\cI(p) = \sum_{\cJ \subseteq \cI} (-1)^{(d+1)\# \cJ} \prod_{n \in \cJ} \(\frac{u_n}{p}\)  
=\sum_{\cJ \subseteq \cI} (-1)^{(d+1)\# \cJ}  \(\frac{\su_\cJ}{p}\).
$$

In what follows, we fix a subset $\cI$ such that $\su_\cJ$ is a non-square for any non-empty set $\cJ\subseteq \cI$
and rewrite~\eqref{eq:P_fandsum} as 
\begin{equation} \label{eq:P_f CharSums}
	\#\mathcal{P}_f(Q)\le \#\cD_f+2^{-\# \cI} \sum_{\cJ \subseteq \cI}  
\left|\sum_{Q\le p\le 2Q}  \(\frac{\su_\cJ}{p}\)\right| 
\end{equation} 
Then we use Corollary~\ref{cor:Legendre-QGRH}  to establish the desired bound.  

\subsection{Proof of Theorem~\ref{thm: P}}
With $N_0$ and $A_0$ as in Lemma~\ref{lem:window_nonsquare}, we choose 
$$
	N=\left\lfloor \frac{(1-\sigma_0)\log Q}{4\log d}\right\rfloor.
$$
We also recall $t_N$ from Lemma~\ref{lem:window_nonsquare} and choose 
$$
\cI = \set{N,N+1,\ldots ,N+t_N}.
$$
 Then, by Corollary~\ref{cor:bound_log un}, 
$$
\log |\su_{\cI}|=\sum_{n=N}^{N+t_N}\log|u_n|\ll\sum_{n=N}^{N+t_N}d^n\ll d^{N+t_N}.
$$
Moreover, by definition of $N$, we have 
$$
d^N\le Q^{(1-\sigma_0)/4} \mand d^{t_N}\ll (\log Q)^{1/5}.
$$ 
Therefore 
\begin{equation} \label{eq: w_I}
\log |\su_{\cI}| \ll  Q^{(1-\sigma_0)/4}  (\log Q)^{1/5}.
\end{equation} 

From the choice of $\cI$, one has 
$$
	\# \cI=t_N+1\ge \frac{\log N}{5\log d}-C,
$$
and whence this yields 
$$
2^{\# \cI}\gg N^{\eta_d}\gg (\log Q)^{\eta_d}.
$$
Hence the contribution to the sum in~\eqref{eq:P_f CharSums} from the term with $\cJ = \emptyset$ is
\begin{equation} \label{eq:C_1st term}
\frac{Q}{2^{\# \cI}\log Q}\ll\frac{Q}{\(\log Q\)^{1+\eta_d}}.
\end{equation} 

Hence, by Corollary~\ref{cor:Legendre-QGRH} and using~\eqref{eq: w_I}, the total contribution from all terms with $\cJ \ne \emptyset$ is 
\begin{equation} \label{eq:C 2nd_term}
Q^{\sigma_0} \frac{(\log Q + \log |\su_{\cI}|)^3}{\log Q} \ll  Q^{\sigma_0} (\log Q)^2 + Q^{3/4+ \sigma_0/4} (\log Q)^{-2/5}. 
\end{equation} 
The combination of~\eqref{eq:C_1st term} and~\eqref{eq:C 2nd_term} implies 
$$
\#\mathcal{P}_f(Q)\ll \frac{Q}{\(\log Q\)^{1+\eta_d}}.
$$

\subsection{Proof of Theorems~\ref{thm: P0} and~\ref{thm:abc_for P} }
Let $N_0$ be as in Lemmas~\ref{lem:tail_nonsquare} and ~\ref{lem:P tail_nonsquare ABC}, respectively. Then, by choosing $\cI=\left\{N_0,\ldots,N_0+t_N\right\}$ with
$$
t_N = \left\lfloor \frac{(1 - \sigma_0)\log Q}{\log(2d^3)} \right\rfloor
$$
and using a similar argument as in the proof of Theorem~\ref{thm: P}, we obtain the desired bounds.  

 \section*{Acknowledgements}

  During the preparation of this paper,  the authors were  supported by  
  Australian Research Council Grants  DP230100530 and FT250100208.  The second author was supported by the Knut and Alice Wallenberg Fellowship, 
 and the third author was supported by an UNSW TFS.  
  
 The first and the second authors  gratefully acknowledge the hospitality and support of the Max Planck Institute for Mathematics in Bonn  and  the Mittag-Leffler Institute in Stockholm, where parts of this work have been carried out, 
   and would also like to thank both institutions for their hospitality 
and excellent working environment.

\end{document}